\documentclass[11pt]{article}
\usepackage[a4paper,margin=1in]{geometry}
\usepackage[T1]{fontenc}
\usepackage{lmodern}
\usepackage{amsmath,amssymb,amsthm}
\usepackage{booktabs}
\usepackage{tikz}
\usepackage[hidelinks]{hyperref}

\newtheorem{theorem}{Theorem}
\newtheorem{lemma}[theorem]{Lemma}
\newtheorem{proposition}[theorem]{Proposition}
\newtheorem{corollary}[theorem]{Corollary}
\theoremstyle{definition}
\newtheorem{example}[theorem]{Example}
\newtheorem{remark}[theorem]{Remark}

\newcommand{\p}{\mathbf{p}}
\newcommand{\cT}{\mathcal{T}}
\newcommand{\stir}[2]{S(#1,#2)}
\DeclareMathOperator{\Log}{ln}

\usepackage{authblk}

\begin{document}
	
	\title{The number of tiered trees of a given tier type}
	
	\author[1\thanks{Email:
		fengming.dong@nie.edu.sg and donggraph@163.com.}]
	{Fengming Dong}
	
	\author[2\thanks{ Email:yhf@zjnu.edu.cn.}]
	{Huifang Yan}

		\author[3\thanks{Corresponding author. Email:
		meiqiaozhang95@163.com and meiqiaozhang@xmu.edu.cn.}]
	{Meiqiao Zhang}
	
		\affil[1]{\small
		National Institute of Education,
		Nanyang Technological University, 
		Singapore}

			\affil[2]{\small Department of Mathematics, Zhejiang Normal University, PR China}
			
		\affil[3]{\small School of Mathematical Sciences, Xiamen  University, China}

	\date{}

\maketitle

\begin{abstract}
For an ordered partition $\p=(p_1,\dots,p_m)$ of $n$, let $\cT_\p$ be the set of
tiered trees on $\{1,\dots,n\}$ with exactly $p_i$ vertices in tier $i$. We
determine the exponential generating function of the numbers $|\cT_\p|$ and deduce
an explicit finite formula for $|\cT_\p|$ with non-negative terms, which is
visibly symmetric in $p_1,\dots,p_m$. We also give a bijective proof of this formula, and we refine it to a formula with
non-negative coefficients for the weight polynomials $P_\p(q)$ of Dugan, Glennon, Gunnells and
Steingr\'{\i}msson. For two tiers it reduces to a single sum
involving Stirling numbers of the second kind.
\end{abstract}

\section{Introduction}

Write $[n]=\{1,\dots,n\}$. A \emph{tiered tree} with $m\ge 2$ tiers is a tree with
vertex set $[n]$ together with a surjective map $t:[n]\to[m]$ such that
$t(v)>t(v')$ whenever $v$ and $v'$ are adjacent and $v>v'$. Trees with different
tiering maps are regarded as different. Tiered trees were introduced by Dugan,
Glennon, Gunnells and Steingr\'{\i}msson~\cite{DGGS}; those with two tiers are the
intransitive (alternating) trees of Postnikov~\cite{Post}. For an ordered partition
$\p=(p_1,\dots,p_m)$ of $n$ into positive parts, let $\cT_\p$ be the set of tiered
trees with $|t^{-1}(i)|=p_i$ for all $i\in[m]$. We address the following problem.

\begin{quote}
\emph{Find an expression for $|\cT_\p|$ in terms of $p_1,\dots,p_m$; in particular,
determine $|\cT_{(p_1,p_2)}|$ in terms of $p_1$ and $p_2$.}
\end{quote}

The weight polynomials $P_\p(q)=\sum_{T\in\cT_\p}q^{w(T)}$ of \cite{DGGS}, and hence the
numbers $|\cT_\p|=P_\p(1)$, are determined implicitly by a generating function of
Gunnells, Letellier and Rodriguez Villegas~\cite{GLRV}; see Theorem~\ref{thm:Z}. We are
not aware of an explicit formula for $|\cT_\p|$ in the literature.

Let $\stir{a}{b}$ denote the Stirling numbers of the second kind, and put
\begin{equation}\label{eq:N}
N_r(\p)=\sum_{i=0}^{r}(-1)^{r-i}\binom{r}{i}\prod_{j=1}^{m}\binom{i}{p_j}.
\end{equation}
By inclusion--exclusion, $N_r(\p)$ is the number of $r\times m$ matrices with entries
in $\{0,1\}$, with column sums $p_1,\dots,p_m$ and with no zero row.

\begin{theorem}
	\label{thm:main}
For every ordered partition $\p=(p_1,\dots,p_m)$ of $n$ with $m\ge2$,
\[
|\cT_\p|=\sum_{r=\max_j p_j}^{n-1}\frac{(n-r)!}{r}\,\stir{n-1}{n-r}\,N_r(\p).
\]
\end{theorem}

\begin{theorem}\label{thm:two}
For all $a,b\ge1$, with $n=a+b$,
\[
|\cT_{(a,b)}|=\sum_{k=1}^{\min(a,b)}\frac{(n-k-1)!}{(a-k)!\,(b-k)!}\,\stir{n-1}{k}.
\]
\end{theorem}

We give two proofs of Theorem~\ref{thm:main}: one by generating functions and Lagrange
inversion, and a bijective one in Section~\ref{sec:bij}. In Section~\ref{sec:q} we refine
Theorem~\ref{thm:main} to a formula for $P_\p(q)$ with non-negative coefficients, give explicit
formulas in terms of $q$-integers, and construct a weight-preserving version of the bijection.

\begin{example}
For $\p=(2,2)$, Theorem~\ref{thm:two} gives
$|\cT_{(2,2)}|=2!\,\stir31+1!\,\stir32=2+3=5$. For $a=2$ it gives
$|\cT_{(2,b)}|=b+(b-1)(2^b-1)=(b-1)2^b+1$. Further values are listed in
Table~\ref{tab:two}.
\end{example}

\begin{table}[ht]
\centering
\begin{tabular}{c|rrrrr}
\toprule
$a\backslash b$ & 1 & 2 & 3 & 4 & 5\\
\midrule
1 & 1 & 1 & 1 & 1 & 1\\
2 & 1 & 5 & 17 & 49 & 129\\
3 & 1 & 17 & 146 & 922 & 4887\\
4 & 1 & 49 & 922 & 11234 & 106439\\
5 & 1 & 129 & 4887 & 106439 & 1679494\\
\bottomrule
\end{tabular}
\caption{The numbers $|\cT_{(a,b)}|$ for $1\le a,b\le5$.}
\label{tab:two}
\end{table}

\section{The generating function}

Let $x,x_1,\dots,x_m$ be indeterminates and define
\[
T=\sum_{\p}|\cT_\p|\,x_1^{p_1}\cdots x_m^{p_m}\,\frac{x^{n}}{n!},
\qquad n=p_1+\cdots+p_m\ge1,
\]
where in this section parts $p_i=0$ (empty tiers) are allowed. Write $T'=\partial
T/\partial x$ and $\partial_i=\partial/\partial x_i$.

\begin{lemma}\label{lem:rec}
$T$ is the unique formal power series with $T|_{x=0}=0$ and
\begin{equation}\label{eq:rec}
T'=\sum_{i=1}^{m}x_i\exp\Bigl(\sum_{j>i}x_j\,\partial_jT\Bigr).
\end{equation}
\end{lemma}

\begin{proof}
Let vertex $1$ of a tiered tree lie in tier $i$. Deleting it leaves a set of tiered
trees, in each of which the unique neighbour of $1$ is marked; since this neighbour
is larger than $1$, it lies in a tier $j>i$. Conversely, given a set of tiered trees on
disjoint label sets partitioning $\{2,\dots,n\}$, each with a marked vertex in a tier
above $i$, joining the marked vertices to a new vertex $1$ in tier $i$ produces a
tiered tree. Trees with a marked vertex in tier $j$ have generating function
$x_j\partial_jT$, so \eqref{eq:rec} follows from the exponential formula. The
coefficient of $x^{k}$ on the right of \eqref{eq:rec} involves only coefficients of
$x^{l}$ in $T$ with $l\le k$, so \eqref{eq:rec} determines $T$ recursively.
\end{proof}

Put
\[
P(s)=\prod_{j=1}^m(1+x_js),\qquad L(s)=\Log P(s),\qquad W(s)=\frac{P(s)-1}{s}.
\]
Since $\Log(1+u)/u=1-u/2+\cdots$, the series
\[
X(s)=\frac{L(s)}{W(s)}=s\cdot\frac{\Log P(s)}{P(s)-1}=s+O(s^2)
\]
has polynomial coefficients in $x_1,\dots,x_m$. Let $s=s(x)=x+\cdots$ be its
compositional inverse, that is, the series defined by
\begin{equation}\label{eq:s}
x\,W(s)=L(s).
\end{equation}

\begin{theorem}\label{thm:gf}
With $s$ defined by \eqref{eq:s},
\[
T'=W(s)=\frac{1}{s}\Bigl(\prod_{j=1}^m(1+x_js)-1\Bigr)
\qquad\text{and}\qquad
x_i\,\partial_iT=\Log(1+x_is)\quad(1\le i\le m).
\]
\end{theorem}

\begin{proof}
We first prove that, with $s=s(x)$ substituted,
\begin{equation}\label{eq:compat}
\partial_i\bigl(W(s)\bigr)=\frac{s'}{1+x_is}\qquad(1\le i\le m).
\end{equation}
Regard $L$, $W$ and $X=L/W$ as functions of the independent variables
$s,x_1,\dots,x_m$, and let the subscripts $s$ and $i$ denote partial derivatives with
respect to $s$ and $x_i$. Differentiating $X(s(x))=x$ gives $s'=1/X_s$ and
$\partial_is=-X_i/X_s$. Hence $\partial_i(W(s))=W_i-W_sX_i/X_s$, and
\eqref{eq:compat} is equivalent to
\[
X_sW_i-X_iW_s=\frac{1}{1+x_is}.
\]
Since $X=L/W$, we have $X_sW_i-X_iW_s=(L_sW_i-L_iW_s)/W$. From $W=(e^{L}-1)/s$ we get
\[
W_i=\frac{e^{L}L_i}{s},\qquad W_s=\frac{e^{L}L_s}{s}-\frac{W}{s},
\]
so that $L_sW_i-L_iW_s=L_iW/s$. As $L_i=s/(1+x_is)$, this proves \eqref{eq:compat}.

Now let $\widetilde T=\int_0^xW(s)\,dx$. By \eqref{eq:compat},
\[
\bigl(x_i\,\partial_i\widetilde T\bigr)'=x_i\,\partial_i\bigl(W(s)\bigr)
=\frac{x_is'}{1+x_is}=\bigl(\Log(1+x_is)\bigr)',
\]
and both $x_i\partial_i\widetilde T$ and $\Log(1+x_is)$ vanish at $x=0$, so they are
equal. Consequently the right-hand side of \eqref{eq:rec}, evaluated at
$\widetilde T$, is the telescoping sum
\[
\sum_{i=1}^mx_i\prod_{j>i}(1+x_js)
=\frac1s\sum_{i=1}^m\Bigl(\prod_{j\ge i}(1+x_js)-\prod_{j>i}(1+x_js)\Bigr)
=\frac{P(s)-1}{s}=W(s)=\widetilde T'.
\]
By the uniqueness in Lemma~\ref{lem:rec}, $\widetilde T=T$.
\end{proof}

\section{Proofs of Theorems \ref{thm:main} and \ref{thm:two}}

\begin{proof}[Proof of Theorem \ref{thm:main}]
By Theorem~\ref{thm:gf} we have $T'=W(s)$. In $T'$ the monomial
$x_1^{p_1}\cdots x_m^{p_m}$ occurs only together with $x^{n-1}$, so we may set $x=1$ and
obtain
\begin{equation}\label{eq:coef}
|\cT_\p|=(n-1)!\,[x_1^{p_1}\cdots x_m^{p_m}]\,W,\qquad W:=W(s)|_{x=1}.
\end{equation}
At $x=1$, equation \eqref{eq:s} reads $W=\Log P(s)=\Log(1+sW)$. Hence
\[
s=g(W),\qquad g(w)=\frac{e^{w}-1}{w},
\]
and therefore
\[
W=\Phi(W),\qquad \Phi(w)=\frac{P(g(w))-1}{g(w)}.
\]
Every coefficient of $\Phi$ is a polynomial in $x_1,\dots,x_m$ without constant term.
We may therefore apply Lagrange inversion to $W=\tau\Phi(W)$ and set $\tau=1$, which
gives
\[
W=\sum_{r\ge1}\frac1r\,[w^{r-1}]\,\frac{\bigl(P(g(w))-1\bigr)^r}{g(w)^r}.
\]
Expanding the $r$-th power by the binomial theorem and comparing with \eqref{eq:N},
\[
[x_1^{p_1}\cdots x_m^{p_m}]\,\bigl(P(g)-1\bigr)^r=N_r(\p)\,g^{n}.
\]
Moreover $N_r(\p)=0$ for $r>n$, since a matrix with $n$ ones has at most $n$ non-zero
rows, and for $r\le n$
\[
[w^{r-1}]\,g(w)^{n-r}=[w^{n-1}]\,(e^w-1)^{n-r}
=\frac{(n-r)!}{(n-1)!}\,\stir{n-1}{n-r}.
\]
Substituting in \eqref{eq:coef} yields
\[
|\cT_\p|=\sum_{r=1}^{n}\frac{(n-r)!}{r}\,\stir{n-1}{n-r}\,N_r(\p).
\]
The term $r=n$ vanishes because $\stir{n-1}{0}=0$ for $n\ge2$, and the terms with
$r<\max_jp_j$ vanish because a column with $r$ entries has sum at most $r$.
\end{proof}

\begin{proof}[Proof of Theorem \ref{thm:two}]
An $r\times2$ matrix with entries in $\{0,1\}$, column sums $a,b$ and no zero row has
$r-b$ rows $(1,0)$, $r-a$ rows $(0,1)$ and $n-r$ rows $(1,1)$. Hence
\[
N_r(a,b)=\frac{r!}{(r-a)!\,(r-b)!\,(n-r)!}
\]
for $\max(a,b)\le r\le n$. Substitute this in Theorem~\ref{thm:main} and put $k=n-r$,
so that $r-a=b-k$ and $r-b=a-k$.
\end{proof}

\section{A bijective proof of Theorem \ref{thm:main}}\label{sec:bij}

We now prove Theorem~\ref{thm:main} by explicit bijections, independently of the
preceding two sections. In this section vertex sets are arbitrary finite sets of
integers, and tiering maps take values in $[m]$ but need not be surjective. The proof has
two parts. Theorem~\ref{thm:code} encodes tiered trees by certain plane trees, and
Proposition~\ref{prop:cycle} counts these by the cycle lemma.

\subsection{Moving a root through the tiers}

Let $L$ be a finite non-empty set of integers. For $1\le j\le m$, let $\mathcal F_j(L)$ be
the set of tiered forests on $L$ in which every component has one marked vertex, its
\emph{root}, and all roots lie in tier $j$. For $0\le j\le m-1$, let $\mathcal G_j(L)$ be
the set of trees on $L$ tiered by $\{1,\dots,m\}\cup\{j+\frac12\}$ with exactly one vertex
in the additional tier $j+\frac12$, which lies between the tiers $j$ and $j+1$ (and below
all other tiers if $j=0$).

\begin{lemma}\label{lem:moves}
The following maps are bijections.
\begin{enumerate}
\item[(a)] $\beta_j:\mathcal F_j(L)\to\mathcal G_{j-1}(L)$ for $1\le j\le m$: move the
smallest root $v$ to tier $j-\frac12$ and join it to all other roots.
\item[(b)] $\alpha_j:\mathcal F_j(L)\to\mathcal G_j(L)$ for $1\le j\le m-1$: move the
largest root $v$ to tier $j+\frac12$ and join it to all other roots.
\end{enumerate}
Both maps leave the tiers of all vertices other than $v$ unchanged.
\end{lemma}

\begin{proof}
(a) The old neighbours of $v$ are not in tier $j$, so they lie on the same side of
tier $j-\frac12$ as of tier $j$, and the old edges remain admissible. The new neighbours
of $v$ are larger than $v$ and lie in tier $j>j-\frac12$, so the new edges are admissible.
The result is connected and acyclic. The inverse map takes the vertex $v$ in tier
$j-\frac12$, deletes all edges from $v$ to vertices in tier $j$, moves $v$ to tier $j$, and
marks $v$ and the former neighbours of $v$ in tier $j$. These neighbours are larger than
$v$, so $v$ is the smallest root, and the two maps are mutually inverse.
(b) The proof is the same with the order reversed: the new neighbours of $v$ are smaller
than $v$ and lie in tier $j<j+\frac12$.
\end{proof}

\begin{figure}[ht]
\centering
\begin{tikzpicture}[x=0.8cm,y=0.95cm,
  v/.style={circle,draw,fill=blue!12,inner sep=1.4pt,font=\small},
  r/.style={v,very thick,fill=orange!35}]
\foreach \x in {0,4.2,8.4,12.6}{
 \foreach \y in {0,1,2} \draw[gray!50,densely dotted] (\x-0.4,\y)--(\x+2.4,\y);}
\node[left,font=\footnotesize] at (-0.5,2) {tier 2};
\node[left,font=\footnotesize] at (-0.5,1) {tier 1};
\node[left,font=\footnotesize] at (-0.5,0) {tier $\frac12$};
\node[r] (a3) at (0,2) {3}; \node[v] (a2) at (1,1) {2}; \node[v] (a4) at (2,2) {4};
\draw (a3)--(a2)--(a4);
\node[v] (b3) at (4.2,1.5) {3}; \node[v] (b2) at (5.2,1) {2}; \node[v] (b4) at (6.2,2) {4};
\draw (b3)--(b2)--(b4);
\node[r] (c3) at (8.4,1) {3}; \node[r] (c2) at (9.4,1) {2}; \node[v] (c4) at (10.4,2) {4};
\draw (c2)--(c4);
\node[v] (d3) at (12.6,1) {3}; \node[v] (d2) at (13.6,0) {2}; \node[v] (d4) at (14.6,2) {4};
\draw (d3)--(d2)--(d4);
\foreach \x/\l in {3.1/\beta_2,7.3/\alpha_1^{-1},11.5/\beta_1}
 \draw[->] (\x-0.35,1.2)--node[above,font=\small]{$\l$}(\x+0.35,1.2);
\foreach \x/\l in {1/\mathcal F_2,5.2/\mathcal G_1,9.4/\mathcal F_1,13.6/\mathcal G_0}
 \node[font=\small] at (\x,-0.7) {$\l(L)$};
\end{tikzpicture}
\caption{The map $\rho_2$ applied to an element of $\mathcal F_2(L)$, $L=\{2,3,4\}$. Roots
are drawn with thick circles. In $\mathcal G_1(L)$, vertex $3$ lies in tier
$\frac32$.}
\label{fig:push}
\end{figure}
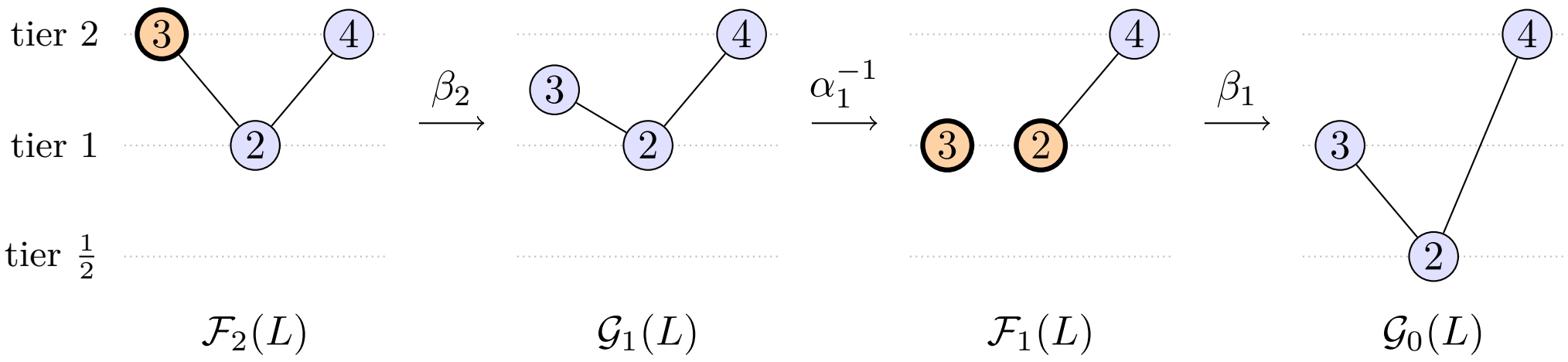

Consequently, for each $j\in[m]$ the composition
\[
\rho_j:\ \mathcal F_j(L)\xrightarrow{\ \beta_j\ }\mathcal G_{j-1}(L)
\xrightarrow{\ \alpha_{j-1}^{-1}\ }\mathcal F_{j-1}(L)
\xrightarrow{\ \beta_{j-1}\ }\mathcal G_{j-2}(L)\longrightarrow\cdots
\xrightarrow{\ \beta_1\ }\mathcal G_0(L)
\]
is a bijection. If $F\in\mathcal F_j(L)$ has $c_i$ vertices in tier $i$ for $i\in[m]$, then
$\rho_j(F)$ has $c_i$ vertices in tier $i$ for $i\ne j$ and $c_j-1$ vertices in tier $j$:
exactly one vertex in tier $j$ has been traded for the vertex in tier $\frac12$. An
example is shown in Figure~\ref{fig:push}.

\subsection{Encoding tiered trees}

\begin{lemma}\label{lem:bottom}
Let $G\in\mathcal G_0(L)$, let $v_1$ be the vertex in tier $\frac12$, and let
$v_2<\cdots<v_k$ be its neighbours, $k\ge1$. Deleting $v_1$ gives a bijection from
$\mathcal G_0(L)$ to the set of pairs consisting of a non-empty subset
$\{v_1<v_2<\cdots<v_k\}$ of $L$ and a sequence $(R_2,\dots,R_k)$ of tiered trees on
disjoint sets with union $L\setminus\{v_1\}$ such that $v_q$ is a vertex of $R_q$.
\end{lemma}

\begin{proof}
Since tier $\frac12$ is the lowest tier, an edge from $v_1$ to a vertex $v$ in any of the
tiers $1,\dots,m$ is admissible if and only if $v>v_1$. Hence $G$ is recovered by joining
$v_1$ to $v_2,\dots,v_k$, and every pair as described arises in this way.
\end{proof}

A \emph{code tree} on a finite set $L$ of labels is a plane tree with white and black nodes
such that
\begin{itemize}
\item the root is white, and children of white nodes are black and vice versa;
\item each white node carries a non-empty set $A\subseteq[m]$ and has $|A|-1$ children;
\item each black node carries a non-empty set $B\subseteq L$ and has $|B|-1$ children;
\item the sets $B$ of the black nodes form a partition of $L$.
\end{itemize}

\begin{theorem}\label{thm:code}
Let $V$ be a finite non-empty set of integers with minimum $u$. There is a bijection
$\Theta$ from the set of tiered trees on $V$ to the set of code trees on
$V\setminus\{u\}$, such that for every $i\in[m]$ the number of vertices of $T$ in tier $i$
equals the number of white nodes of $\Theta(T)$ whose set $A$ contains $i$.
\end{theorem}

\begin{proof}
We define $\Theta$ recursively on $|V|$. Let $T$ be a tiered tree on $V$, let $i$ be the
tier of $u$, and let $j_1<\cdots<j_a$ be the distinct tiers of the neighbours of $u$. Since
$u$ is the minimum, $i<j_1$. The root of $\Theta(T)$ is a white node with
\[
A=\{i,j_1,\dots,j_a\},
\]
and its $a$ children, from left to right, are obtained as follows from $j=j_1,\dots,j_a$.

\smallskip\noindent
\emph{Step 1.} The components of $T-u$ containing the neighbours of $u$ in tier $j$, with
these neighbours as roots, form an element $F_j$ of $\mathcal F_j(L_j)$ for some non-empty
set $L_j$. The sets $L_{j_1},\dots,L_{j_a}$ partition $V\setminus\{u\}$.

\smallskip\noindent
\emph{Step 2.} Apply $\rho_j$ to $F_j$, and apply Lemma~\ref{lem:bottom} to
$\rho_j(F_j)\in\mathcal G_0(L_j)$. This gives a set $B=\{v_1<\cdots<v_k\}$ and
trees $R_2,\dots,R_k$ with $v_q\in V(R_q)$.

\smallskip\noindent
\emph{Step 3.} The child belonging to $j$ is a black node with set $B$. Its $k-1$ children
are the roots of $\Theta(R_2^*),\dots,\Theta(R_k^*)$, in this order. Here $R_q^*$ is
obtained from $R_q$ by relabelling its vertices by the order-preserving bijection
$V(R_q)\to\{u\}\cup(V(R_q)\setminus\{v_q\})$.

\smallskip
The minimum of the vertex set of $R_q^*$ is $u$, so the labels occurring in
$\Theta(R_q^*)$ are those in $V(R_q)\setminus\{v_q\}$. Together with $B$ they form a
partition of $L_j$, and $\Theta(T)$ is a code tree on $V\setminus\{u\}$. For $|V|=1$ it is a
single white node with $|A|=1$.

Each step is reversible. The set $A$ determines $i=\min A$ and $j_1<\cdots<j_a$. Given
$j$ and the corresponding black node with its subtrees, recursion gives the trees $R_q^*$;
since $v_q\in B$ is known, the relabelling can be undone, and Lemma~\ref{lem:bottom} and
$\rho_j^{-1}$ recover $F_j$. Joining $u$, placed in tier $i$, to all roots of all $F_j$
gives a tiered tree because $u$ is smaller than, and in a lower tier than, every root. Hence
$\Theta$ is a bijection.

Finally, consider the tiers. The vertex $u$ accounts for the element $i\in A$. For each
$j\in A\setminus\{i\}$, the passage from $F_j$ to $\rho_j(F_j)$ removes one vertex from tier
$j$, which accounts for $j\in A$, and keeps all other tier sizes. The remaining vertices
in tiers $1,\dots,m$ are those of $R_2,\dots,R_k$. The assertion follows by induction.
\end{proof}

\begin{example}\label{ex:five}
Write a white node as $A[\dots]$ and a black node as $(B)[\dots]$, with the children in the
brackets, and omit empty brackets. For $\p=(2,2)$, the five tiered trees, given as paths,
have the codes shown below, where the vertices in tier $2$ are underlined.
\begin{center}
\begin{tabular}{lll}
\toprule
tree & code tree & $r$\\
\midrule
$\underline2-1-\underline4-3$ & $\{1,2\}\bigl[(2,4)\bigl[\{1,2\}[(3)]\bigr]\bigr]$ & 2\\
$\underline4-1-\underline3-2$ & $\{1,2\}\bigl[(2,3)\bigl[\{1,2\}[(4)]\bigr]\bigr]$ & 2\\
$\underline3-1-\underline4-2$ & $\{1,2\}\bigl[(3,4)\bigl[\{1,2\}[(2)]\bigr]\bigr]$ & 2\\
$1-\underline3-2-\underline4$ & $\{1,2\}\bigl[(2,3,4)\bigl[\{1\},\{2\}\bigr]\bigr]$ & 3\\
$1-\underline4-2-\underline3$ & $\{1,2\}\bigl[(2,3,4)\bigl[\{2\},\{1\}\bigr]\bigr]$ & 3\\
\bottomrule
\end{tabular}
\end{center}
Here $r$ is the number of white nodes. In the fourth row, $T-1$ is the forest on the left of
Figure~\ref{fig:push}; its image under $\rho_2$ gives $B=\{2,3,4\}$ and the one-vertex trees
$R_2$ and $R_3$ in tiers $1$ and $2$.
\end{example}

\subsection{Counting code trees}

For $\p=(p_1,\dots,p_m)$ with $n=p_1+\cdots+p_m$, let $\mathcal C_r(\p)$ be the set of code
trees on $\{2,\dots,n\}$ with exactly $r$ white nodes, in which for each $i\in[m]$ exactly
$p_i$ white nodes have $i\in A$. The number of black nodes is
$\sum(|A|-1)=n-r$.

\begin{proposition}\label{prop:cycle}
For $n\ge2$ and $1\le r\le n-1$ there is a bijection between $\mathcal C_r(\p)\times[r]$ and
the set of pairs $(M,\pi)$, where $M$ is an $r\times m$ matrix with entries in $\{0,1\}$, with
column sums $p_1,\dots,p_m$ and no zero row, and $\pi$ is an ordered partition of
$\{2,\dots,n\}$ into $n-r$ non-empty blocks.
\end{proposition}

\begin{proof}
Let $(M,\pi)$ be given. The rows of $M$ are the indicator vectors of non-empty sets
$A_1,\dots,A_r\subseteq[m]$ with $\sum_i(|A_i|-1)=n-r$. Distribute the blocks of
$\pi$ in order: $A_1$ receives the first $|A_1|-1$ blocks, $A_2$ the next $|A_2|-1$ blocks,
and so on. Let $D_i$ consist of $A_i$ and the sequence of its blocks, and let $d_i$ be the
sum of $|B|-1$ over these blocks. Then
\[
\sum_{i=1}^r d_i=(n-1)-(n-r)=r-1 .
\]
Think of $D_i$ as a white node with its black children, having $d_i$ free places for white
grandchildren. Reading the white nodes of a code tree in preorder identifies the code
trees in $\mathcal C_r(\p)$ with the sequences $(D_1,\dots,D_r)$ satisfying
\[
\sum_{i=1}^{h}(d_i-1)\ge0\quad(1\le h<r),\qquad \sum_{i=1}^r(d_i-1)=-1 .
\]
By the cycle lemma, exactly one of the $r$ cyclic shifts
$(D_{l},D_{l+1},\dots,D_r,D_1,\dots,D_{l-1})$, $l\in[r]$, satisfies these conditions. Map
$(M,\pi)$ to the corresponding code tree and the index $l$. Conversely, the code tree gives
the shifted sequence, and $l$ tells how to rotate it back to $(D_1,\dots,D_r)$, from which
$M$ and $\pi$ are read off.
\end{proof}

\begin{proof}[Bijective proof of Theorem \ref{thm:main}]
By Theorem~\ref{thm:code} with $V=[n]$, $\Theta$ restricts to a bijection from $\cT_\p$ to
the disjoint union of the sets $\mathcal C_r(\p)$. If $\mathcal C_r(\p)\ne\emptyset$, then
$r\ge\max_jp_j$, since each white node contributes at most one to $p_j$; and $r\le n-1$,
since $\{2,\dots,n\}\neq\emptyset$ requires at least one black node. The number of ordered
partitions of an $(n-1)$-set into $n-r$ blocks is $(n-r)!\,\stir{n-1}{n-r}$, so
Proposition~\ref{prop:cycle} gives
$r\,|\mathcal C_r(\p)|=N_r(\p)\,(n-r)!\,\stir{n-1}{n-r}$. Summing over $r$ proves the
theorem.
\end{proof}

\begin{remark}
In particular, the $r$-th term in Theorem~\ref{thm:main} is the number of trees
$T\in\cT_\p$ for which $\Theta(T)$ has $r$ white nodes, so each term is an integer. The
decomposition also explains Theorem~\ref{thm:gf}: with $W=T'$, and $s$ the exponential
generating function of $\bigcup_L\mathcal G_0(L)$ in which the vertex in tier $\frac12$ has
weight $1$, reading off the root of a code tree and then its children gives
\[
W=\sum_{\emptyset\ne A\subseteq[m]}s^{|A|-1}\prod_{i\in A}x_i=\frac{P(s)-1}{s},
\qquad
s=\sum_{k\ge1}\frac{x^kW^{k-1}}{k!}=\frac{e^{xW}-1}{W}.
\]
We have also tested $\Theta$ and its inverse by computer on all $33\,925$ tiered trees with
tiering map $[n]\to[m]$ not necessarily surjective and $m=2$, $2\le n\le7$; $m=3$,
$2\le n\le6$; $m\in\{4,5\}$, $2\le n\le5$.
\end{remark}

\section{The weight polynomials}\label{sec:q}

We extend the results to the weight polynomials $P_\p(q)=\sum_{T\in\cT_\p}q^{w(T)}$.
Recall from \cite{DGGS} that $w(T)=0$ if $T$ has one vertex. Otherwise let $u$ be the
smallest vertex of $T$, let $T_1,\dots,T_d$ be the components of $T-u$, and let $u_i$ be
the neighbour of $u$ in $T_i$. Then
\[
w(T)=\sum_{i=1}^d\bigl(w_i+w(T_i)\bigr),\qquad
w_i=\#\{v\in V(T_i): v<u_i,\ t(v)>t(u)\}.
\]
As before we allow empty tiers. Write $h=q-1$, $[k]_q=(q^k-1)/(q-1)$ and
$[k]_q!=[1]_q\cdots[k]_q$, let $\tau_i$ be the operator replacing $x_i$ by $qx_i$, and put
\[
T_q=\sum_\p P_\p(q)\,x_1^{p_1}\cdots x_m^{p_m}\frac{x^n}{n!},\qquad
Z=\exp\bigl(T_q/h\bigr),
\]
so that $T_q|_{q=1}=T$. Let
\[
R_n=R_n(x_1,\dots,x_m;q)=\sum_{p_1+\cdots+p_m=n}
\frac{[n]_q!}{[p_1]_q!\cdots[p_m]_q!}\,x_1^{p_1}\cdots x_m^{p_m}
\]
be the Rogers--Szeg\H{o} polynomials.

\subsection{The generating function}

We repeatedly use that, if $X$ is a set of $N$ integers, then
$\sum_{v\in X}q^{\#\{y\in X:\,y<v\}}=[N]_q$, and that $[N]_q+\frac1h=\frac{q^N}h$.

\begin{theorem}[{case of one set of variables of \cite[Section~5]{GLRV}}]\label{thm:Z}
\[
\exp\Bigl(\frac{T_q}{q-1}\Bigr)=\sum_{n\ge0}R_n(x_1,\dots,x_m;q)\,
\frac{1}{n!}\Bigl(\frac{x}{q-1}\Bigr)^n .
\]
\end{theorem}

\begin{proof}
Write $Z=\sum_n\widetilde R_n\,x^n/(h^nn!)$, so $\widetilde R_0=1$; we show that
$\widetilde R_n=R_n$. We have $hZ'=T_q'Z$. The coefficient of $x^n/n!$ in $T_q'Z$
counts the following objects: a vertex $1$ in some tier $i$, and a set of tiered trees $T_\nu$ on
disjoint sets with union $\{2,\dots,n+1\}$, each of which is either joined to $1$ or not.
If $T_\nu$ is not joined to $1$, its weight is $q^{w(T_\nu)}/h$. If it is joined to $1$, the
neighbour of $1$ may be any of the $N_\nu$ vertices of $T_\nu$ in tiers above $i$, and these
choices contribute $q^{w(T_\nu)}[N_\nu]_q$ in total. Hence each $T_\nu$ contributes
$q^{w(T_\nu)}\bigl([N_\nu]_q+\frac1h\bigr)=q^{N_\nu}\,q^{w(T_\nu)}/h$. The factor $q^{N_\nu}$ is
produced by $\tau_{i+1}\cdots\tau_m$. Therefore
\begin{equation}\label{eq:pascal}
hZ'=\sum_{i=1}^mx_i\,\tau_{i+1}\cdots\tau_mZ,\qquad\text{that is,}\qquad
\widetilde R_{n+1}=\sum_{i=1}^mx_i\,\tau_{i+1}\cdots\tau_m\widetilde R_n .
\end{equation}
The polynomials $R_n$ satisfy the same recursion, because
$[p_1+\cdots+p_m]_q=\sum_iq^{p_{i+1}+\cdots+p_m}[p_i]_q$, and $R_0=1$.
\end{proof}

Since $R_n$ is symmetric in $x_1,\dots,x_m$, so is $T_q$. This gives a short proof of
the following identity, whose elementary proof was asked for in \cite{DGGS} and first
given in \cite{DY}.

\begin{corollary}[{\cite{DGGS,DY}}]\label{cor:sym}
$P_\p(q)=P_{\pi(\p)}(q)$ for every permutation $\pi$ of the parts.
\end{corollary}

Comparing coefficients gives, for every $j\in[m]$,
\begin{equation}\label{eq:shift}
(\tau_j-1)R_n=(q^n-1)\,x_jR_{n-1}.
\end{equation}
Define
\begin{equation}\label{eq:sq}
s_q=\frac1Z\sum_{n\ge1}(q^n-1)\,R_{n-1}\,\frac{x^n}{h^n\,n!}.
\end{equation}

\begin{lemma}\label{lem:sq}
\begin{enumerate}
\item[(a)] $\displaystyle\frac{\tau_jZ}{Z}=1+x_js_q$ for every $j\in[m]$.
\item[(b)] $\displaystyle T_q'=\sum_{\emptyset\ne A\subseteq[m]}\ \prod_{i\in A}x_i
\prod_{\substack{j\in A\\ j>a}}\bigl(\tau_{a+1}\tau_{a+2}\cdots\tau_{j-1}\,s_q\bigr)$,
where $a=\min A$.
\item[(c)] $s_q$ is the exponential generating function of the pairs $(v,\mathcal R)$, where
$v$ is a label and $\mathcal R$ is a set of tiered trees $R$ on the remaining labels, each
with a marked vertex $v_R>v$. Here $v$ has no tier, and the pair has weight
\[
\prod_{R\in\mathcal R}q^{\,w(R)+\#\{c\in V(R):\ v<c<v_R\}} .
\]
\end{enumerate}
\end{lemma}

\begin{proof}
(a) follows from Theorem~\ref{thm:Z} and \eqref{eq:shift}. For (b), \eqref{eq:pascal} gives
\[
T_q'=\frac{hZ'}{Z}=\sum_{a=1}^mx_a\,\frac{\tau_{a+1}\cdots\tau_mZ}{Z},
\]
and by (a)
\[
\frac{\tau_{a+1}\cdots\tau_mZ}{Z}
=\prod_{j=a+1}^m\tau_{a+1}\cdots\tau_{j-1}\Bigl(\frac{\tau_jZ}{Z}\Bigr)
=\prod_{j=a+1}^m\bigl(1+x_j\,\tau_{a+1}\cdots\tau_{j-1}s_q\bigr).
\]
Expanding the product gives (b). For (c), multiply the generating function of the pairs by
$Z$. The coefficient of $x^n/n!$ in the product counts a label $v\in[n]$ and a set of
tiered trees $R$ on the other labels, each either marked at a vertex larger than $v$ or
of weight $q^{w(R)}/h$. If $R$ has $N_R$ vertices larger than $v$, then these possibilities
contribute $q^{w(R)}\bigl([N_R]_q+\frac1h\bigr)=q^{N_R}q^{w(R)}/h$. Since $\sum_RN_R=n-v$,
the coefficient is
\[
\sum_{v=1}^nq^{n-v}\,\frac{R_{n-1}}{h^{n-1}}=\frac{(q^n-1)R_{n-1}}{h^n},
\]
in agreement with \eqref{eq:sq}.
\end{proof}

\begin{corollary}[{\cite{DGGS,DY}}]\label{cor:onetwo}
$P_{(1,a,b)}(q)=P_{(a+1,b+1)}(q)$ for all $a,b\ge1$.
\end{corollary}

\begin{proof}
For three variables $z,u,v$, the coefficient of $z^1$ in $R_n(z,u,v;q)$ is
$[n]_qR_{n-1}(u,v;q)$. Hence the coefficient of $z^1$ in $T_q=h\ln Z$ is the series $s_q$
for the two variables $u,v$. For two variables, Lemma~\ref{lem:sq}(b) reads
$T_q'=u+v+uv\,s_q$. Comparing coefficients gives the claim, as in the proof of
Corollary~\ref{cor:onetwoone} below.
\end{proof}

\subsection{A positive formula}

Let $C$ be a code tree. Let $b$ be a black node of $C$ with block
$\{v_1<\cdots<v_k\}$, and let $C_2,\dots,C_k$ be the subtrees at its children, from
left to right. Let $A$ be the set of the parent of $b$, let $a=\min A$, and let $j\in A$ be
the element to which $b$ belongs: if $b$ is the $l$-th child, then $j$ is the $(l+1)$-st
smallest element of $A$. Define
\begin{equation}\label{eq:stat}
\begin{aligned}
\sigma(b)&=\sum_{\ell=2}^k\#\{c:\ c\text{ is a label in }C_\ell,\ v_1<c<v_\ell\}\\
&\quad+\sum_{a<i<j}\#\{\text{white nodes in }C_2,\dots,C_k\text{ whose set contains }i\},
\end{aligned}
\end{equation}
and let $\sigma(C)$ be the sum of $\sigma(b)$ over all black nodes $b$ of $C$.

\begin{theorem}\label{thm:q}
For every ordered partition $\p$ of $n$ with $m\ge2$ parts,
\[
P_\p(q)=\sum_{r=\max_jp_j}^{n-1}P_{\p,r}(q),\qquad
P_{\p,r}(q)=\sum_{C\in\mathcal C_r(\p)}q^{\sigma(C)} .
\]
The polynomials $P_{\p,r}(q)$ have non-negative integer coefficients, and
$P_{\p,r}(1)=\frac{(n-r)!}{r}\stir{n-1}{n-r}N_r(\p)$ is the $r$-th term in
Theorem~\ref{thm:main}.
\end{theorem}

\begin{proof}
We show by induction on $|L|$ that, for every finite set $L$ of integers larger than $u$ and
every prescribed number of vertices in each tier, $\sum q^{w(T)}$ over the tiered trees $T$
on $\{u\}\cup L$ equals $\sum q^{\sigma(C)}$ over the corresponding code trees $C$ on $L$. For
$L=\emptyset$ both sums are $1$.

The first sum is a coefficient of $T_q'$, which we expand by Lemma~\ref{lem:sq}(b). The set
$A$ is the set of the root of $C$, and the factor belonging to $j\in A$, $j>a$, corresponds
to the black child $b$ belonging to $j$. By Lemma~\ref{lem:sq}(c), an object counted by
$s_q$ is a label $v_1$ together with labels $v_2<\cdots<v_k$ larger than $v_1$ and tiered
trees $R_2,\dots,R_k$ with $v_\ell\in V(R_\ell)$. We relabel $R_\ell$ by an order-preserving
map to $R_\ell^*$ with vertex set $\{u\}\cup(V(R_\ell)\setminus\{v_\ell\})$, as in the
proof of Theorem~\ref{thm:code}. This does not change the weight. The exponent
$\#\{c\in V(R_\ell):v_1<c<v_\ell\}$ depends only on $v_1$, $v_\ell$ and the label set
$V(R_\ell)\setminus\{v_\ell\}$, and it is the $\ell$-th term in the first sum of
\eqref{eq:stat}. The operator $\tau_{a+1}\cdots\tau_{j-1}$ multiplies the weight by $q$ to
the power of the number of vertices of $R_2,\dots,R_k$ in tiers strictly between $a$ and
$j$, which is the second sum in \eqref{eq:stat}. Both factors depend only on the label sets
and the tier sizes, so by induction we may replace the sum of $q^{w(R_\ell^*)}$ by the sum of
$q^{\sigma(C_\ell)}$ over code trees $C_\ell$.

With $L=\{2,\dots,n\}$ this proves the first formula. The value at $q=1$ was
determined in Section~\ref{sec:bij}.
\end{proof}

\begin{example}\label{ex:q}
For $\p=(2,2)$, the first code tree in Example~\ref{ex:five} has $\sigma=1$, since
$2<3<4$, and the others have $\sigma=0$. Thus $P_{(2,2)}(q)=(q+2)+2=q+4$. Similarly,
\begin{align*}
P_{(2,3)}(q)&=(q^2+5q+8)+3,\\
P_{(3,3)}(q)&=(q^4+4q^3+10q^2+19q+16)+(2q^3+12q^2+32q+44)+6,
\end{align*}
where the summands correspond to $r=3,4$ and to $r=3,4,5$, respectively.
\end{example}

\begin{remark}\label{rem:notTheta}
(a) The bijection $\Theta$ does not carry $w$ to $\sigma$; the two statistics are only
equidistributed on each $\cT_\p$. (A modification of $\Theta$ that carries $w$ to $\sigma$ is given in
Theorem~\ref{thm:wbij}.) For example, the tree $1-\underline4-2-\underline3$ in
Example~\ref{ex:five} has weight $1$, but its code tree has $\sigma=0$.
(b) While $P_\p(q)$ is symmetric in the parts of $\p$, the summands $P_{\p,r}(q)$ are not:
$P_{(1,1,2),2}(q)=q^2+3q+8$, but $P_{(1,2,1),2}(q)=5q+7$.
(c) For two tiers the second sum in \eqref{eq:stat} is empty, so $\sigma$ involves only the
labels.
(d) The construction of trees from their smallest vertex also gives the positive recursion
\[
T_q'=\sum_{i=1}^mx_i\exp\Bigl(\sum_\p[p_{i+1}+\cdots+p_m]_q\,P_\p(q)\,
x_1^{p_1}\cdots x_m^{p_m}\frac{x^n}{n!}\Bigr),
\]
which reduces to Lemma~\ref{lem:rec} at $q=1$.
(e) Theorem~\ref{thm:q} has been checked by computer against the definition of $w$ and
against Theorem~\ref{thm:Z} on the $33\,925$ trees mentioned in Section~\ref{sec:bij}.
\end{remark}

\subsection{\texorpdfstring{The limit $q\to1$}{The limit q -> 1}}

Theorem~\ref{thm:gf} can be derived from Theorem~\ref{thm:Z} by letting $q\to1$. Although $Z$
itself has no limit, the quotients in Lemma~\ref{lem:sq} do. The only additional information
needed is that the coefficients $P_\p(q)$ of $T_q$ are polynomials in $q$.

\begin{proof}[Second proof of Theorem \ref{thm:gf}]
Write $T_q(x)$, $Z(x)$ to display the variable $x$. Integrating
$Z=\sum_nR_nx^n/(h^nn!)$ term by term, we see that \eqref{eq:sq} is equivalent to
\[
s_q=\frac1h\int_x^{qx}\frac{Z(y)}{Z(x)}\,dy
=x\int_0^1\exp\Bigl(\frac{T_q(x+h\theta x)-T_q(x)}{h}\Bigr)d\theta ,
\]
where we substituted $y=x(1+h\theta)$. The coefficients of the exponent are polynomials in
$q$ and $\theta$, and at $q=1$ the exponent equals $\theta xT'$. Hence $s_q$ has a value $s$ at
$q=1$, and
\begin{equation}\label{eq:lim1}
s=x\int_0^1e^{\theta xT'}d\theta=\frac{e^{xT'}-1}{T'} .
\end{equation}
Similarly, $\tau_jZ/Z=\exp\bigl((\tau_jT_q-T_q)/h\bigr)$ takes the value
$\exp(x_j\partial_jT)$ at $q=1$, so Lemma~\ref{lem:sq}(a) becomes
\[
x_j\partial_jT=\Log(1+x_js)\qquad(1\le j\le m).
\]
Finally, at $q=1$ the operators $\tau_i$ are trivial, and Lemma~\ref{lem:sq}(b) becomes
\[
T'=\sum_{\emptyset\ne A\subseteq[m]}s^{|A|-1}\prod_{i\in A}x_i
=\frac1s\Bigl(\prod_{j=1}^m(1+x_js)-1\Bigr)=W(s).
\]
By \eqref{eq:lim1}, $xW(s)=xT'=\Log(1+sT')=\Log P(s)=L(s)$, which is \eqref{eq:s}. So $s$ is the
series in Theorem~\ref{thm:gf}, and all assertions are proved.
\end{proof}

\subsection{Explicit formulas}\label{sec:explicit}

We now evaluate the sums in Theorem~\ref{thm:q}. First we note that no product formula can
hold: the polynomials
\[
P_{(2,3)}(q)=q^2+5q+11,\qquad P_{(2,3),3}(q)=q^2+5q+8
\]
are irreducible over $\mathbb Q$ and their roots have absolute values $\sqrt{11}$ and
$\sqrt8$. Hence neither is a product of a rational number and $q$-integers $[k]_q$, although
$P_{\p,r}(1)$ is a product of simple factors and $N_r(\p)$. There are, however,
formulas as sums of products of $q$-integers. The first one uses a different refinement.

An \emph{increasing tree} on $[n]$ is a tree rooted at $1$ in which every vertex $v\ne1$ is
larger than its parent $\pi(v)$. The subtree of $v$ consists of $v$ and its descendants.

\begin{proposition}\label{prop:inc}
For every ordered partition $\p$ of $n$,
\[
P_\p(q)=\sum_{(I,t)}\ \prod_{v=2}^n\bigl[N_{I,t}(v)\bigr]_q,\qquad
N_{I,t}(v)=\#\{y\text{ in the subtree of }v:\ t(y)>t(\pi(v))\},
\]
where $I$ runs over the increasing trees on $[n]$ and $t$ over the maps $[n]\to[m]$ with
$|t^{-1}(i)|=p_i$ for all $i$.
\end{proposition}

\begin{proof}
Let $T$ be a tiered tree with smallest vertex $u$. For each component $T_i$ of $T-u$, the
neighbour of $u$ may be any vertex of $T_i$ in a tier above $t(u)$, and summing $q^{w_i}$ over
these choices gives $[N_i]_q$, where $N_i$ is the number of such vertices. Now make the
smallest vertex of $T_i$ a child of $u$, so that $V(T_i)$ becomes its subtree, and continue
recursively in the components.
\end{proof}

The second formula evaluates $P_{\p,r}(q)$. The \emph{shape} of a code tree is obtained by
forgetting the labels, that is, by replacing each block $B$ by its size. Let
$\mathcal S_r(\p)$ be the set of shapes of the elements of $\mathcal C_r(\p)$. For a black
node $b$ with children $c_2,\dots,c_k$, so that $|B|=k$, let $n_\ell$ be $1$ plus the sum of the
block sizes in the subtree at $c_\ell$, and let $\kappa(b)$ be the second sum in
\eqref{eq:stat}, which depends only on the shape. Put
\begin{equation}\label{eq:angle}
\langle n\rangle_\theta=\frac{(1+h\theta)^n-1}{h}
=\sum_{g=1}^n\binom ng\theta^g(1-\theta)^{n-g}\,[g]_q .
\end{equation}

\begin{theorem}\label{thm:hook}
\[
P_{\p,r}(q)=(n-1)!\sum_{S\in\mathcal S_r(\p)}\ \prod_{b}
\frac{q^{\kappa(b)}}{(k-1)!}\int_0^1\prod_{\ell=2}^{k}
\frac{\langle n_\ell\rangle_\theta}{n_\ell}\,d\theta ,
\]
where the product is over the black nodes $b$ of $S$, and $k$ and $n_2,\dots,n_k$ depend on $b$.
Each factor is a polynomial in $q$ with non-negative rational coefficients, and at $q=1$ it
equals $1/k!$.
\end{theorem}

\begin{proof}
Let $y$ be a further variable, and let $W_y=\sum_{N\ge1}c_N\,x^{N-1}/(N-1)!$ be the exponential
generating function of code trees $C$ with weight $y^{r}q^{\sigma(C)}\prod_ix_i^{p_i}$, where $C$ has
$r$ white nodes, $p_i$ of which contain $i$, and $N-1$ is the number of labels. By
\eqref{eq:stat}, reading off the root and its children gives
\[
W_y=\sum_{\emptyset\ne A\subseteq[m]}y\prod_{i\in A}x_i
\prod_{\substack{j\in A\\ j>a}}\tau_{a+1}\cdots\tau_{j-1}\,s_y ,
\qquad a=\min A,
\]
where $s_y$ is the generating function of a black node with its subtrees, without the second sum
in \eqref{eq:stat} for this node. We claim that
\begin{equation}\label{eq:sy}
s_y=x\int_0^1\exp\Bigl(\sum_{N\ge1}c_N\,\frac{x^N}{N!}\,\langle N\rangle_\theta\Bigr)d\theta .
\end{equation}
Consider a black node with smallest element $v_1$, and call the set consisting of $v_\ell$ and the
labels in $C_\ell$ the $\ell$-th component. If the component has $N$ elements, $g$ of which are larger than
$v_1$, then summing over the choice of $v_\ell$ gives the factor $[g]_q$, and the code tree on
the other $N-1$ labels contributes $c_N$. Let $M$ be the number of labels other than $v_1$, and
$G$ the number of those larger than $v_1$. Once the partition of the other
$M$ labels into components and their relative order are fixed, the position of $v_1$ is
determined by $G$. On the other hand, there are $\binom MG$ ways to split $M$ labels into
$G$ larger and $M-G$ smaller ones, and
\[
\frac{1}{M!}\binom MG\int_0^1\theta^G(1-\theta)^{M-G}\,d\theta=\frac1{(M+1)!} .
\]
Thus, in
exponential generating functions, each label other than $v_1$ is independently larger than
$v_1$ with weight $\theta$ and smaller with weight $1-\theta$, and one integrates over $\theta$. By
\eqref{eq:angle}, a component with $N$ elements has total weight $c_N\langle N\rangle_\theta$, and
\eqref{eq:sy} follows.

Since $c_N/N!=\frac1N[x^{N-1}]W_y$, expanding the exponential in \eqref{eq:sy} and iterating the
two equations expresses $W_y$ as a sum over shapes, in which a black node contributes
$\frac{x}{(k-1)!}\int_0^1$, its $\ell$-th child contributes $\langle n_\ell\rangle_\theta/n_\ell$, and
the operators $\tau$ contribute $q^{\kappa(b)}$. The coefficient of $y^r\prod_ix_i^{p_i}x^{n-1}$,
multiplied by $(n-1)!$, is $P_{\p,r}(q)$. Non-negativity is clear from \eqref{eq:angle}, and at
$q=1$ we have $\langle n\rangle_\theta=n\theta$ and $\int_0^1\theta^{k-1}d\theta=1/k$.
\end{proof}

For the largest values of $r$ this becomes completely explicit. The first formula below
corresponds to the shapes with one black node, the second to those with two.

\begin{corollary}\label{cor:closed}
\begin{enumerate}
\item[(a)] For every $\p$ with $m\ge2$ parts,
\[
P_{\p,n-1}(q)=\sum_{1\le i<j\le m}\binom{n-2}{\p-e_i-e_j}\,q^{\,p_{i+1}+\cdots+p_{j-1}},
\]
where the symbol is the multinomial coefficient with lower entries $\p-e_i-e_j$, and $e_i$ is
the $i$-th unit vector.
\item[(b)] For $a,b\ge2$ and $n=a+b$,
\[
P_{(a,b),n-2}(q)=\binom{n-4}{a-2}\Bigl(\sum_{j=2}^{n-1}\binom{n-1}j[j-1]_q-(n-2)\Bigr).
\]
\item[(c)] For $b\ge1$,
\[
P_{(2,b)}(q)=\sum_{j=2}^{b+1}\binom{b+1}{j}\,[j-1]_q .
\]
\end{enumerate}
\end{corollary}

\begin{proof}
(a) The root has $A=\{i,j\}$ and its black child has block $\{2,\dots,n\}$ and $n-2$ children
with one-element sets. These can be chosen in $\binom{n-2}{\p-e_i-e_j}$ ways, and only the
second sum in \eqref{eq:stat} contributes.

(b) Now two white nodes have $A=\{1,2\}$, and the other $n-4$ are leaves, whose sets can be
chosen in $\binom{n-4}{a-2}$ ways. Let the black child of the root have $f$ leaves and one
further child, and let the other black node have $e$ leaves, so $e+f=n-4$. In
the notation of Lemma~\ref{lem:sq}(c), the pair $(v,\mathcal R)$ at the root consists of $v$,
of $f$ one-vertex trees with labels larger than $v$, and of a tree $R$ with $e+2$ vertices. If
$g$ vertices of $R$ are larger than $v$, there are $\binom{f+g}{g}$ ways to distribute the
labels, and the choice of $v_R$ contributes $[g]_q$. The other black node contributes $1$. So
the second factor is
\[
\sum_{f=0}^{n-4}\ \sum_{g=1}^{n-2-f}\binom{f+g}{g}[g]_q
=\sum_{g=1}^{n-2}[g]_q\sum_{f=0}^{\min(n-2-g,\,n-4)}\binom{f+g}{g}.
\]
For $g\ge2$ the inner sum is $\binom{n-1}{g+1}$; for $g=1$ it is
$\binom{n-2}2=\binom{n-1}2-(n-2)$.

(c) For $b\ge2$, at most two white nodes have two-element sets, so
$P_{(2,b)}=P_{(2,b),n-1}+P_{(2,b),n-2}$ with $n=b+2$. By (a) the first summand is
$b=n-2$, and (b) gives the result. For $b=1$ both sides are $1$.
\end{proof}

For example, $P_{(2,3)}(q)=6+4[2]_q+[3]_q=q^2+5q+11$. The formulas of this subsection were
also checked by computer for small $\p$.

\subsection{A weight-preserving bijection}\label{sec:wbij}

We finally modify $\Theta$ so that it carries $w$ to $\sigma$. Let $K$ be a connected graph and
let $\omega$ be a linear order on its edges. For a spanning tree $T$ and an edge
$e\notin T$, let $C(T,e)$ be the cycle in $T\cup e$. The external activity $\mathrm{ea}_\omega(T)$ is
the number of edges $e\notin T$ that are smallest in $C(T,e)$. By \cite{DGGS,DY}, $w(T)$ is the
external activity of $T$ in the complete tiered graph $K_T$ determined by the tiers of $T$,
where the edges $\{x<y\}$ are ordered lexicographically by $(x,y)$.

\begin{lemma}\label{lem:swap}
Let $\omega$ and $\omega'$ differ only by exchanging two consecutive edges $e,f$.
Define $\varphi(T)$ as follows. If exactly one of $e,f$ is in $T$, say $g\notin T$ and
$g'\in T$ with $\{g,g'\}=\{e,f\}$, if moreover $g'\in C(T,g)$ and all other edges of $C(T,g)$ are
larger than $e$ and $f$, then $\varphi(T)=T-g'+g$. Otherwise $\varphi(T)=T$. Then $\varphi$ is an
involution on the spanning trees of $K$, and
$\mathrm{ea}_{\omega'}(\varphi(T))=\mathrm{ea}_\omega(T)$.
\end{lemma}

\begin{proof}
If $\varphi(T)=T$, then no edge outside $T$ changes its activity when $\omega$ is replaced by
$\omega'$. Now let $T'=\varphi(T)=T-g'+g$. Then $C(T',g')=C(T,g)=:C$, so $T'$ satisfies the same
condition and $\varphi(T')=T$. In $C$ the two smallest edges are $e$ and $f$. Hence $g$ is
active for $(T,\omega)$ if and only if $g<_\omega g'$, which holds if and only if
$g'<_{\omega'}g$, that is, if and only if $g'$ is active for $(T',\omega')$. Let $d\notin T\cup\{g\}$ be
another edge. If $g'\notin C(T,d)$, then $C(T',d)=C(T,d)$. If $g'\in C(T,d)$, then
$C(T',d)=C(T,d)\mathbin{\triangle}C$. If $d$ is active for $(T,\omega)$, then $d<g'$, so $d$ is
smaller than $e$ and $f$ and hence than all edges of $C$; thus $d$ is active for
$(T',\omega')$. The converse follows by symmetry.
\end{proof}

By sorting $\omega$ into any other order $\omega'$ through exchanges of consecutive edges (say by
bubble sort), we obtain an explicit bijection
$\psi_{\omega,\omega'}$ on the spanning trees of $K$ with
$\mathrm{ea}_{\omega'}\circ\psi_{\omega,\omega'}=\mathrm{ea}_\omega$.

For $F\in\mathcal F_j(L)$ with components $C$ and roots $y_C$ put
\begin{align*}
w^-(F)&=\sum_C\bigl(w(C)+\#\{c\in V(C)\text{ in tier }j:\ c<y_C\}\bigr),\\
w^+(F)&=\sum_C\bigl(w(C)+\#\{c\in V(C)\text{ in tier }j:\ c>y_C\}\bigr).
\end{align*}
Let $\mu_j:\mathcal F_j(L)\to\mathcal F_j(L)$ replace, in each component, the $k$-th smallest
vertex in tier $j$ as root by the $k$-th largest one. Then $w^+(\mu_j(F))=w^-(F)$. For
$G\in\mathcal G_i(L)$ with $v$ in tier $i+\frac12$, let $K_G$ be the complete tiered graph
determined by the tiers of $G$, and define two orders on its edges:
\begin{itemize}
\item $\lambda^+$: first the edges $vx$ with $x$ in tier $i+1$, by decreasing $x$;
\item $\lambda^-$: first the edges $vx$ with $x$ in tier $i$, or, if $i=0$, all edges $vx$, by
increasing $x$;
\end{itemize}
in both cases followed by all remaining edges in lexicographic order.

\begin{lemma}\label{lem:special}
\begin{enumerate}
\item[(a)] $\mathrm{ea}_{\lambda^+}(\beta_j(F))=w^+(F)$ for $F\in\mathcal F_j(L)$, $1\le j\le m$.
\item[(b)] $\mathrm{ea}_{\lambda^-}(\alpha_j(F))=w^-(F)$ for $F\in\mathcal F_j(L)$, $1\le j<m$.
\item[(c)] For $G\in\mathcal G_0(L)$, $\mathrm{ea}_{\lambda^-}(G)$ is the exponent of $q$ in
Lemma~\ref{lem:sq}(c), where $\mathcal R$ consists of the components of $G-v$ marked at the
neighbours of $v$.
\end{enumerate}
\end{lemma}

\begin{proof}
In each case call the edges listed first \emph{special}, and let $F$ be the forest obtained from
the tree $G$ in question by deleting its special edges; in (c), delete also $v$.
In (a) and (b) this is the given forest $F$, once $v$ is put back into tier $j$. Let $e$ be an
edge of $K_G$ not in $G$.

Suppose $e$ is not special. If $C(G,e)$ contains a special edge, then $e$ is not active.
Otherwise the ends of $e$ lie in the same component $C$ of $F$, and $e$ is active in $G$ if and
only if it is active for $C$ in the lexicographic order. These edges contribute $\sum_Cw(C)$.

Suppose $e=vx$ is special. Let $C$ be the component of $F$ containing $x$, and let $y$ be its root.
If $v\in C$, which happens only in (a) and (b), then $y=v$, and $e$ is the only special
edge in $C(G,e)$, so $e$ is active. The number of these edges is the number of $c\in V(C)$ in tier
$j$ with $c>y$ in (a), and with $c<y$ in (b).
If $v\notin C$, then the special edges in $C(G,e)$ are $vx$ and $vy$, so $e$ is active if and only
if $vx$ precedes $vy$, that is, $x>y$ in (a) and $x<y$ in (b) and (c). In (a) we have $y>v$, so
every $c\in V(C)$ in tier $j$ with $c>y$ gives an edge $vc$ of $K_G$. In (b) we have $y<v$, and the
same holds for every $c\in V(C)$ in tier $j$ with $c<y$. In (c) the edges $vx$ of $K_G$ are those
with $x>v$, so the active ones correspond to the $c\in V(C)$ with $v<c<y$. In all cases we obtain
the claimed numbers.
\end{proof}

Let $\psi$ denote the bijection $\psi_{\lambda^+,\lambda^-}$ on the spanning trees of $K_G$, applied to
$G\in\mathcal G_i(L)$. It does not change the tiers. For $j\in[m]$ define
\[
\rho_j^w=(\psi\beta_1\mu_1)\,(\alpha_1^{-1}\psi\beta_2\mu_2)\cdots
(\alpha_{j-1}^{-1}\psi\beta_j\mu_j):\ \mathcal F_j(L)\to\mathcal G_0(L),
\]
where the rightmost factor is applied first. By Lemma~\ref{lem:special}, $\rho_j^w$ is a bijection which
takes $w^-$ to the weight in Lemma~\ref{lem:sq}(c), and it has the same effect on the tier
sizes as $\rho_j$.

\begin{theorem}\label{thm:wbij}
Define $\Theta_w$ in the same way as $\Theta$ in Theorem~\ref{thm:code}, with $\rho_j$ replaced
by $\rho^w_j$ in Step~2, and with the following step added before Step~1:

\smallskip\noindent
\emph{Step 0.} Let $i$ be the tier of the smallest vertex $u$. In each component $C$ of $T-u$, if
the neighbour of $u$ is the $k$-th vertex, in increasing order of labels, among the vertices of $C$ in
tiers above $i$, then replace it by the $k$-th vertex of the same set when ordered by tier first and
by label within each tier.

\smallskip\noindent
Then $\Theta_w$ is a bijection from the tiered trees on $V$ to the code trees on
$V\setminus\{u\}$ which preserves the tier sizes as in Theorem~\ref{thm:code}, and
$\sigma(\Theta_w(T))=w(T)$ for every $T$.
\end{theorem}

\begin{proof}
Step~0 is reversible, so $\Theta_w$ is a bijection and preserves the tier sizes by the proof of
Theorem~\ref{thm:code}. For the weight, consider a component $C$ of $T-u$ and let $y$ be the
new neighbour of $u$ in $C$, in tier $j$. By the choice of $y$, the contribution $w_C$ of $C$ to
$w(T)$, apart from $w(C)$, is
\[
w_C=\#\{c\in V(C):\ i<t(c)<j\}+\#\{c\in V(C):\ t(c)=j,\ c<y\}.
\]
Summing over the components with $y$ in tier $j$, we obtain $w^-(F_j)$ plus the number of
vertices of $F_j$ in tiers strictly between $i$ and $j$. The map $\rho_j^w$ preserves the latter
number, which is the second sum in \eqref{eq:stat}, and takes $w^-(F_j)$ to
$\sum_\ell\bigl(w(R_\ell)+\#\{c\in V(R_\ell):v_1<c<v_\ell\}\bigr)$. The second terms give the first sum in
\eqref{eq:stat}, and $w(R_\ell)=w(R_\ell^*)=\sigma(\Theta_w(R_\ell^*))$ by induction.
\end{proof}

Together with Theorem~\ref{thm:code}, this is a bijective proof of Theorem~\ref{thm:q}. For
$\p=(2,2)$, the tree $1-\underline4-2-\underline3$ of weight $1$ is now mapped to
$\{1,2\}\bigl[(2,4)\bigl[\{1,2\}[(3)]\bigr]\bigr]$, for which $\sigma=1$. We have checked
$\Theta_w$, its inverse and the identity $\sigma\circ\Theta_w=w$ by computer on all $15\,547$ tiered
trees with $t:[n]\to[m]$ and $m\in\{2,3\}$, $2\le n\le6$; $m=4$, $2\le n\le5$; $m=5$,
$2\le n\le4$.

\section{Consequences and remarks}

\begin{corollary}[{\cite{DGGS}; \cite[Theorem~3.6]{YYZ}; see also \cite{DY}}]
$|\cT_\p|$ does not depend on the order of the parts of $\p$.
\end{corollary}

\begin{proof}
$N_r(\p)$ is symmetric in $p_1,\dots,p_m$.
\end{proof}

\begin{corollary}[{\cite{DGGS}; see also \cite{DY}}]\label{cor:onetwoone}
$|\cT_{(1,a,b)}|=|\cT_{(a+1,b+1)}|$ for all $a,b\ge1$.
\end{corollary}

\begin{proof}
Take $m=3$ with variables $z,u,v$. By Theorem~\ref{thm:gf}, $z\,\partial_zT=\Log(1+zs)$,
so the coefficient of $z^1$ in $T$ is $s_0:=s|_{z=0}$, the series $s$ for the two
variables $u,v$. For these two variables, Theorem~\ref{thm:gf} reads
$T'=u+v+uv\,s_0$. Hence
\[
\sum_{a,b\ge0}|\cT_{(1,a,b)}|\,u^av^b\frac{x^{a+b+1}}{(a+b+1)!}
=s_0=\frac{T'-u-v}{uv}
=\sum_{a,b\ge0}|\cT_{(a+1,b+1)}|\,u^{a}v^{b}\frac{x^{a+b+1}}{(a+b+1)!}.\qedhere
\]
\end{proof}

These are the cases $q=1$ of the identities $P_\p(q)=P_{\pi(\p)}(q)$ and
$P_{(1,p_1,p_2)}(q)=P_{(p_1+1,p_2+1)}(q)$ for the weight polynomials, which are proved via Tutte polynomials in \cite{DY} and in
Corollaries~\ref{cor:sym} and~\ref{cor:onetwo} above.

\begin{corollary}
If $\p=(1,1,\dots,1)$ with $n\ge2$ parts, then
\[
|\cT_\p|=\sum_{r=1}^{n-1}(r-1)!\,(n-r)!\,\stir nr\,\stir{n-1}{n-r}.
\]
\end{corollary}

\begin{proof}
Here $N_r(\p)$ counts the surjections $[n]\to[r]$, so $N_r(\p)=r!\,\stir nr$.
\end{proof}

For $n=3,4,5$ this gives $5$, $60$ and $1324$.

Theorem~\ref{thm:gf} also yields the known formulas in which only $n$ and $m$ are fixed.
Let $\cT_{n,m}$ be the set of tiered trees on $[n]$ with tiering map $t:[n]\to[m]$ not
necessarily surjective, and let $\cT_{n,m,k}$ be the subset of those with $t(1)=k$.

\begin{corollary}[{\cite[Theorem~3.2]{DGGS}, \cite[Theorem~1.1 and Corollary~3.5]{YYZ}}]
\label{cor:total}
For $n,m\ge2$ and $1\le k\le m$,
\begin{align*}
|\cT_{n,m}|&=\frac{1}{n\,m^{n-1}}\sum_{k_1+\cdots+k_m=n}\binom{n}{k_1,\dots,k_m}
\Bigl(\sum_{j=1}^m(m-j)k_j\Bigr)^{n-1},\\
|\cT_{n,m,k}|&=\frac{m-k}{m^{n-1}}\sum_{k_1+\cdots+k_m=n-1}\binom{n-1}{k_1,\dots,k_m}
\Bigl(m-k+\sum_{j=1}^m(m-j)k_j\Bigr)^{n-2},
\end{align*}
where the sums are over non-negative integers $k_1,\dots,k_m$.
\end{corollary}

\begin{proof}
Set $x_1=\cdots=x_m=1$. Then $P(s)=(1+s)^m$, and \eqref{eq:s} reads $xT'=m\Log(1+s)$.
Put $V=\Log(1+s)$, so that $xT'=mV$. Since $T'=\bigl((1+s)^m-1\bigr)/s=\sum_{j=1}^{m}(1+s)^{m-j}$,
we obtain
\[
V=\frac{x}{m}\,\Psi(V),\qquad \Psi(v)=\sum_{j=1}^{m}e^{(m-j)v}.
\]
By Lagrange inversion,
\[
|\cT_{n,m}|=(n-1)!\,[x^{n-1}]\,T'=(n-1)!\,m\,[x^n]\,V
=\frac{(n-1)!}{n\,m^{n-1}}\,[v^{n-1}]\,\Psi(v)^n ,
\]
and expanding $\Psi(v)^n$ by the multinomial theorem gives the first formula. By the proof
of Lemma~\ref{lem:rec} and Theorem~\ref{thm:gf}, the trees with $t(1)=k$ contribute
$\prod_{j>k}(1+s)=e^{(m-k)V}$ to $T'$. Hence
\[
|\cT_{n,m,k}|=(n-1)!\,[x^{n-1}]\,e^{(m-k)V}
=\frac{(n-2)!\,(m-k)}{m^{n-1}}\,[v^{n-2}]\,e^{(m-k)v}\,\Psi(v)^{n-1},
\]
which gives the second formula.
\end{proof}

\begin{remark}[Relation to known results]
For $m=2$, eliminating $s$ from $W=x_1+x_2+x_1x_2s$ and $1+sW=e^{xW}$ gives
\[
(W-x_1)(W-x_2)=x_1x_2\,e^{xW}.
\]
With $x_1=t$, $x_2=1$ and $W=F+t$ this is $F(F+t-1)=t\,e^{x(F+t)}$, the equation
quoted in \cite[(6.4)]{GGT} and attributed there to Postnikov~\cite{Post}. Thus
Theorem~\ref{thm:two} follows from a known functional equation by Lagrange inversion.
For general $m$, the first formula of Corollary~\ref{cor:total} was obtained in
\cite{DGGS} by generating functions together with geometric results of \cite{GLRV}, and
was proved bijectively in \cite{YYZ}, where the second formula also appears. The proof
above does not use the geometric results. Neither paper gives a formula for $|\cT_\p|$
with $\p$ fixed; its symmetry in the parts of $\p$ is proved bijectively in
\cite[Theorem~3.6]{YYZ}. A symmetric function approach to the
enumeration of tiered trees is developed in \cite{DILRV}.
\end{remark}

\begin{remark}[The generating function of \cite{GLRV}]
Theorem~\ref{thm:Z} is the case of one set of variables of a generating function in
\cite[Section~5]{GLRV}, which arises there in the study of Kac polynomials of quivers. Extracting $P_\p(q)$ from it directly introduces the denominator
$(q-1)^{n-1}$, so neither the positivity of the coefficients nor the value at $q=1$ is
apparent. Theorem~\ref{thm:q} makes both visible.
\end{remark}

\begin{remark}[Numerical verification]
For each tiering map $t$, the number of tiered trees with this map is the number of
spanning trees of the complete tiered graph determined by $t$, which the matrix-tree
theorem computes. Summing over $t$ confirms Theorem~\ref{thm:main} for all
$143$ ordered partitions $\p$ with $m=2$, $n\le10$; $m=3$, $n\le8$; $m=4$, $n\le7$; and
$m\in\{5,6\}$, $n\le6$. The program is given in the appendix.
\end{remark}

\begin{remark}[Questions]
(1) Corollary~\ref{cor:closed} evaluates $P_{(a,b),r}(q)$ for $r=n-1$ and $r=n-2$ in terms of
binomial coefficients and $q$-integers. Theorem~\ref{thm:hook} gives a finite formula in the
other cases, but the number of shapes grows quickly. Is there a formula with a
bounded number of summations for each fixed $n-r$, or one for $P_\p(q)$ that is
visibly symmetric in the parts of $\p$ and has non-negative terms?
(2) The bijection $\Theta_w$ uses the sorting of edges in Lemma~\ref{lem:swap}. Is there a
direct description of the maps $\psi$ on $\mathcal G_i(L)$?
\end{remark}

\medskip
\noindent\textbf{Declaration on the use of AI:}
During the preparation of this work, the authors used AI systems to assist in exploring potential approaches to the proof of Theorem~\ref{thm:main}. All AI-generated suggestions were
verified and refined by the authors, who take full responsibility for the correctness and originality of the paper.

\noindent {\bf Data availability statement}:  Not applicable.

\end{document}